\documentclass[12pt,reqno,twoside,a4paper]{amsart}

\usepackage[T1]{fontenc}
\usepackage{lmodern}
\usepackage{graphicx}
\usepackage{microtype}
\usepackage[a4paper,textwidth=16cm,textheight=23.5cm,footskip=24pt,centering]{geometry}
\usepackage{mathtools,amssymb,amsthm,bm}
\usepackage[inline]{enumitem}
\setlist[enumerate,1]{label=(\arabic*),ref=\arabic*}
\setlist[enumerate,2]{label=(\theenumi.\arabic*),
  ref=\theenumi.\arabic*,leftmargin=*}
\setlist[enumerate,3]{label=(\theenumii.\arabic*),
  ref=\theenumii.\arabic*,leftmargin=*}
\setlist[enumerate,4]{label=(\theenumiii.\arabic*),
  ref=\theenumiii.\arabic*,leftmargin=*}
\numberwithin{figure}{section}

\theoremstyle{plain}

\theoremstyle{definition}

\theoremstyle{remark}

\theoremstyle{plain}

\DeclarePairedDelimiter{\norm}{\lVert}{\rVert}
\DeclarePairedDelimiter{\abs}{\lvert}{\rvert}

\newenvironment{acknowledgments}
  {\par\small\noindent\textsc{Acknowledgments.}\enspace}
  {\par\addvspace{\bigskipamount}}
\newenvironment{AIDisclosure}
  {\par\small\noindent\textsc{Usage of LLMs.}\enspace}
  {\par\medskip}

\usepackage[dvipsnames]{xcolor}
\definecolor{githubrefcolor}{HTML}{356AA8}
\newcommand{\leanfolderbranch}{%
  \textcolor{gray}{%
    \raisebox{0.6ex}{\rule{0.4pt}{0.9ex}\kern-0.4pt\rule{1.1em}{0.4pt}}}%
  \hspace{0.35em}%
}
\usepackage{fontawesome5}
\usepackage{xstring}
\usepackage{seqsplit}

\newif\ifpaperdraft
\paperdraftfalse                 % Change to \paperdrafttrue while editing.
\ifpaperdraft
  \usepackage[right]{showlabels}
  
  \usepackage[colorinlistoftodos,textsize=tiny]{todonotes}
  \newcommand{\todoJesus}[1]{%
    \todo[color=purple!30,bordercolor=purple]{J: #1}}
  \newcommand{\todoSteffen}[1]{%
    \todo[color=blue!30,bordercolor=blue]{S: #1}}
\else
  \newcommand{\todoJesus}[1]{}
  \newcommand{\todoSteffen}[1]{}
\fi

\usepackage[
  bookmarksopen,
  bookmarksdepth=3,
  colorlinks=true,
  linkcolor=purple,
  citecolor=purple,
  filecolor=purple,
  urlcolor=purple,
  linktocpage=true,
  backref=page
]{hyperref}

\AtBeginDocument{%
  \ifdefined\backrefalt
    \renewcommand*{\backrefalt}[4]{%
      \ifcase #1\relax
      \or {\small (\(\uparrow\)~#2)}%
      \else {\small (\(\uparrow\)~#2)}%
      \fi}
  \fi
}

\newcommand{\leanrepo}{%
  https://github.com/RWTHAnalysisApplications/PhaseRetrieval}
\newcommand{\leancommit}{v0.1.0}

\makeatletter

\newcommand{\github@breakable@text}[1]{%
	\begingroup
	\edef\github@breakable@result{#1}%
	\texttt{\expandafter\seqsplit\expandafter{\github@breakable@result}}%
	\endgroup
}

\newcommand{\github@ref}[3]{%
	\href{#3}{\textcolor{githubrefcolor}{#1\,#2}}%
}

\newcommand{\github@ref@literal}[3]{%
  \href{#3}{%
    \textcolor{githubrefcolor}{%
      #1%
      \if\relax\detokenize{#2}\relax%
      \else%
        \,\texttt{\detokenize{#2}}%
      \fi%
    }%
  }%
}

\newcommand{\github@faicon}[1]{{\scriptsize #1}}

\DeclareRobustCommand{\leanicon}{%
	\begingroup
	\footnotesize
	\leavevmode
	\ooalign{%
		\hfil\(\bm\forall\)\hfil\cr
		\hfil\kern0.018em\(\bm\forall\)\hfil\cr
		\hfil\kern0.036em\(\bm\forall\)\hfil\cr
		\hfil\kern-0.018em\(\bm\forall\)\hfil\cr
		\hfil\kern-0.036em\(\bm\forall\)\hfil\cr
	}%
	\endgroup
}

\DeclareRobustCommand{\leanfileicon}{%
	\begingroup
	\leavevmode
	\setbox0=\hbox{{\footnotesize\faFile}}%
	\ooalign{%
		\box0\cr
		\hfil
			\raisebox{0ex}{%
				\fontsize{7.4}{7.4}\selectfont
				\textcolor{white}{\ensuremath{\bm{\forall}}}%
			}%
		\hfil\cr
	}%
	\endgroup
}

\newcommand{\github@strip@suffix}[1]{%
	\IfSubStr{#1}{?}{\StrBefore{#1}{?}[#1]}{}%
	\IfSubStr{#1}{\#}{\StrBefore{#1}{\#}[#1]}{}%
}

\newcommand{\github@repo@text}[1]{%
	\begingroup
	\StrBehind{#1}{github.com/}[\github@path]%
	\github@strip@suffix{\github@path}%
	\IfSubStr{\github@path}{/}{%
		\StrBehind{\github@path}{/}[\github@afterowner]%
		\IfSubStr{\github@afterowner}{/}%
		{\StrBefore{\github@afterowner}{/}[\github@text]}%
		{\let\github@text\github@afterowner}%
	}{%
		\let\github@text\github@path
	}%
	\github@breakable@text{\github@text}%
	\endgroup
}

\newcommand{\github@path@text}[2]{%
	\begingroup
	\IfSubStr{#1}{/#2/}{%
		\StrBehind{#1}{/#2/}[\github@path]%
		\github@strip@suffix{\github@path}%
		\IfSubStr{\github@path}{/}%
		{\StrBehind{\github@path}{/}[\github@text]%
		 \github@breakable@text{\github@text}}%
		{\github@repo@text{#1}}%
	}{%
		\def\github@text{#1}%
		\github@breakable@text{\github@text}%
	}%
	\endgroup
}

\newcommand{\github@line@text}[1]{%
	\begingroup
	\StrBehind{#1}{/blob/}[\github@path]%
	\github@strip@suffix{\github@path}%
	\IfSubStr{\github@path}{/}%
	{\StrBehind{\github@path}{/}[\github@file]}%
	{\StrBehind{#1}{github.com/}[\github@file]\github@strip@suffix{\github@file}}%
	\StrBehind{#1}{\#}[\github@line]%
	\IfSubStr{\github@line}{?}{\StrBefore{\github@line}{?}[\github@line]}{}%
	\github@breakable@text{\github@file}\space%
	\github@breakable@text{\github@line}%
	\endgroup
}

\newcommand{\github@repo@default}[1]{%
	\github@ref{\github@faicon{\faGithub}}{\github@repo@text{#1}}{#1}%
}

\newcommand{\github@folder@default}[1]{%
	\github@ref{\github@faicon{\faFolderOpen}}{\github@path@text{#1}{tree}}{#1}%
}

\newcommand{\github@file@default}[1]{%
	\github@ref{\github@faicon{\faFileCode}}{\github@path@text{#1}{blob}}{#1}%
}

\newcommand{\github@line@default}[1]{%
	\github@ref{\leanicon}{\github@line@text{#1}}{#1}%
}

\newcommand{\github@tree@default}[1]{%
	\begingroup
	\StrBehind{#1}{/tree/}[\github@treepath]%
	\github@strip@suffix{\github@treepath}%
	\IfSubStr{\github@treepath}{/}%
	{\endgroup\github@folder@default{#1}}%
	{\endgroup\github@repo@default{#1}}%
}

\newcommand{\github@auto@default}[1]{%
	\IfSubStr{#1}{/blob/}{%
		\IfSubStr{#1}{\#L}%
		{\github@line@default{#1}}%
		{\github@file@default{#1}}%
	}{%
		\IfSubStr{#1}{/tree/}%
		{\github@tree@default{#1}}%
		{\github@repo@default{#1}}%
	}%
}

\newcommand{\github@auto@literal}[2]{%
	\IfSubStr{#2}{/blob/}{%
		\IfSubStr{#2}{\#L}%
		{\github@ref@literal{\leanicon}{#1}{#2}}%
		{\github@ref@literal{\leanfileicon}{#1}{#2}}%
	}{%
		\IfSubStr{#2}{/tree/}%
		{\github@tree@literal{#1}{#2}}%
		{\github@ref@literal{\github@faicon{\faGithub}}{#1}{#2}}%
	}%
}

\newcommand{\github@tree@literal}[2]{%
  \begingroup
  \StrBehind{#2}{/tree/}[\github@treepath]%
  \github@strip@suffix{\github@treepath}%
  \IfSubStr{\github@treepath}{/}%
    {\endgroup\github@ref@literal{\github@faicon{\faFolderOpen}}{#1}{#2}}%
    {\endgroup\github@ref@literal{\github@faicon{\faGithub}}{#1}{#2}}%
}

\NewDocumentCommand{\gh}{om}{%
	\IfNoValueTF{#1}%
	{\github@auto@default{#2}}%
	{\github@auto@literal{#1}{#2}}%
}

\makeatother

\makeatletter
\NewDocumentCommand{\leanfile}{om}{%
	\IfNoValueTF{#1}%
	{\gh{\leanrepo/blob/\leancommit/#2}}%
	{\github@ref@literal{\github@faicon{\faFileCode}}%
	 {#1}{\leanrepo/blob/\leancommit/#2}}%
}
\makeatother

\newcommand{\leanresult}[3]{%
	\textup{\gh[#1]{\leanrepo/blob/\leancommit/#2\#L#3}}%
}

\definecolor{leankeywordcolor}{HTML}{214A87}
\definecolor{leanpunctcolor}{HTML}{CF5C00}
\definecolor{leanoperatorcolor}{HTML}{3366A3}
\definecolor{leannumbercolor}{HTML}{0000CF}

\newcommand{\leanfolder}[2]{%
  \subsubsection*{%
    \texorpdfstring{%
      \upshape\color{githubrefcolor}%
      \gh[#1]{\leanrepo/tree/\leancommit/#2}:\nopunct%
    }{#1}%
  }%
}

\newcommand{\leansubfolder}[2]{%
  \paragraph*{%
    \texorpdfstring{%
      \hspace*{0.5em}\upshape\leanfolderbranch\color{githubrefcolor}%
      \gh[#1]{\leanrepo/tree/\leancommit/#2}:\nopunct%
    }{#1}%
  }%
}

\makeatletter

\NewDocumentEnvironment{leanequation}{m m m}
{%
	\def\leaneq@url{\leanrepo/blob/\leancommit/#2\#L#3}%
	\let\leaneq@original@tagform\tagform@
	\def\tagform@##1{%
		\leaneq@original@tagform{%
			##1,\,%
			\href{\leaneq@url}{\textcolor{githubrefcolor}{\leanicon}}%
		}%
	}%
	\begin{equation}%
}
{%
	\end{equation}%
	\ignorespacesafterend
}

\makeatother

\newcommand{\leantagtext}[3]{%
  {\footnotesize(%
    \href{\leanrepo/blob/\leancommit/#2\#L#3}{%
      \textcolor{githubrefcolor}{\ttfamily
        \resizebox{!}{\fontcharht\font`I}{\leanicon}%
        \,\detokenize{#1}}})}%
}

\NewDocumentEnvironment{leanequation*}{m m m}
{%
	\begin{equation*}%
	\tag*{\makebox[1sp][r]{\leantagtext{#1}{#2}{#3}}}%
}
{%
	\end{equation*}%
	\ignorespacesafterend
}

\usepackage{xcolor}
\usepackage{listings}

\lstdefinelanguage{Lean}{
  sensitive=true,
  morekeywords={import,namespace,section,end,open,variable,
    def,abbrev,theorem,example,inductive,structure,instance,
    where,deriving,fun,let,in,match,with,if,then,else,by},
  morekeywords=[2]{rfl,simp,exact,intro,apply,rw,cases,induction},
  morecomment=[l]{--},
  morecomment=[n]{/-}{-/},
  morestring=[b]",
  literate=
    {→}{{$\to$}}1
    {∀}{{$\forall$}}1
    {∃}{{$\exists$}}1
    {≤}{{$\leq$}}1
    {≠}{{$\neq$}}1
}

\newif\ifLeanInlineNumbers
\makeatletter
\ExplSyntaxOn
\lst@AddToHook{OutputOther}{
  \ifLeanInlineNumbers
    \ifx\lst@currstyle\relax
      \tl_set:No \l_tmpa_tl {\the\lst@token}
      \exp_args:NnV \regex_match:nnT {\A [0-9]+ \Z} \l_tmpa_tl
        {\def\lst@thestyle{\color{leannumbercolor}\bfseries}}
    \fi
  \fi
}
\ExplSyntaxOff
\makeatother

\lstdefinestyle{LeanInline}{
  language=Lean,
  basicstyle=\ttfamily\small\color{black}\LeanInlineNumberstrue,
  keywordstyle=\color{leankeywordcolor}\bfseries,
  keywordstyle=[2]\color{leankeywordcolor}\bfseries,
  columns=fullflexible,
  keepspaces=true,
  showstringspaces=false,
  backgroundcolor={},
  literate=*
    {��}{{\ensuremath{\Bbbk}}}1
    {Φ}{{\ensuremath{\Phi}}}1
    {ℝ}{{\ensuremath{\mathbb{R}}}}1
    {ℂ}{{\ensuremath{\mathbb{C}}}}1
    {ℕ}{{\ensuremath{\mathbb{N}}}}1
    {ω}{{\ensuremath{\omega}}}1
    {λ}{{\ensuremath{\lambda}}}1
    {∀}{{\color{leanoperatorcolor}\ensuremath{\forall}}}1
    {∃}{{\color{leanoperatorcolor}\ensuremath{\exists}}}1
    {→}{{\color{leanoperatorcolor}\ensuremath{\to}}}1
    {↦}{{\color{leanoperatorcolor}\ensuremath{\mapsto}}}1
    {≤}{{\color{leanoperatorcolor}\ensuremath{\leq}}}1
    {≠}{{\color{leanoperatorcolor}\ensuremath{\neq}}}1
    {‖}{{\color{leanoperatorcolor}\ensuremath{\Vert}}}1
    {•}{{\color{leanoperatorcolor}\ensuremath{\bullet}}}1
    {=}{{\color{leanoperatorcolor}=}}1
    {+}{{\color{leanoperatorcolor}+}}1
    {-}{{\color{leanoperatorcolor}-}}1
    {*}{{\color{leanoperatorcolor}*}}1
    {/}{{\color{leanoperatorcolor}/}}1
    {.}{{\color{leanoperatorcolor}.}}1
    {|}{{\color{leanoperatorcolor}|}}1
    {(}{{\color{leanpunctcolor}\bfseries(}}1
    {)}{{\color{leanpunctcolor}\bfseries)}}1
    {:}{{\color{leanpunctcolor}\bfseries:}}1
    {,}{{\color{leanpunctcolor}\bfseries,}}1
}

\title[%
  {\fontsize{10.8}{13}\selectfont P}hase%
  {\fontsize{10.8}{13}\selectfont R}etrieval:\ a Lean 4 library]{%
  {\large P}hase{\large R}etrieval:\ a Lean 4 library}

\author[S. Carstensen]{Steffen Carstensen}
\address{Steffen Carstensen, Department of Mathematics, RWTH Aachen}
 \email{carstensen@mathc.rwth-aachen.de}

\author[J. Illescas-Fiorito]{Jes\'us Illescas-Fiorito}
\address{Jes\'us Illescas-Fiorito,
  Dpto. de An\'alisis Matem\'atico y Matem\'atica Aplicada,
  UCM}

\email{jillesca@ucm.es}

\date{}

\hypersetup{
  pdftitle={PhaseRetrieval: a Lean 4 library},
  pdfauthor={Steffen Carstensen and Jes\'us Illescas-Fiorito},
  pdfsubject={A Lean 4 library for phase retrieval},
}

\begin{document}

\begin{abstract}
  We introduce a Lean~4 library for the theory of phase
  retrieval and
  stable phase retrieval across its various settings and formulations.
  Its main goal is to support and simplify the formalization of research papers
  by providing a carefully designed
  body of shared definitions and results. This is done following a
  \emph{semiautoformalization} approach: LLMs are
  used to propose code, which is carefully reviewed and usually refined by
  humans, who make the
  major decisions about the library's mathematical content, implementation, and
  organization.
  We also expect this approach to lead to new mathematical insights and
help bring together research efforts across the different communities
studying these problems. With this aim, we conceive the library as a
community effort and describe possible extensions and ways for anyone
to contribute to its development.
\end{abstract}

\maketitle
\vspace{-1em}

{\centering
  \small \textit{Date:} December 29, 2026\par
}

\section{Introduction}

\gh[PhaseRetrieval]{\leanrepo} is a community-driven Lean 4 library for
the theory of phase retrieval and stable phase retrieval across its various
contexts and formulations. This project aims to provide a shared, reusable
foundation that makes the formalization of new results in the area easier and
faster, as well as their integration within the existing body of formalized
mathematics.

This library builds on
\gh[Mathlib]{https://github.com/leanprover-community/mathlib4}, a
community-developed Lean 4 library covering a broad range of mathematics, and
\gh[BanLat]{https://github.com/davidmunozlahoz/banlat}, a library devoted
specifically to the theory of Banach lattices. Notably, these libraries differ
in scope, design, and even in the pace at which they are developed, as discussed
extensively
in the companion paper \cite{MunozLahoz2026}. Our approach in this library
follows that of BanLat, described there as \emph{semiautoformalization}: most
of the code we present, particularly the proofs, is suggested by LLMs (large
language
models), with constant human approval, polishing and revision. All major
decisions regarding the library's structure, mathematical content, and
implementation are ultimately made by humans, who nevertheless benefit
from the assistance of these modern \emph{coding experts}.

The use of LLMs allows us to build this library at a pace that keeps up 
with our current research interests and commitments without compromising quality. 
They also simplify the process of contributing to the library, making it easier 
for other researchers to join the project.

\subsection*{Notation and conventions}
References to code are provided as external links to the library's GitHub
repository. Links to folders, files, and named Lean declarations
(definitions or theorems) are displayed, for example, as
\gh[Core]{\leanrepo/tree/\leancommit/PhaseRetrieval/Retrieval/Core},
\leanfile[Basic.lean]{PhaseRetrieval/Retrieval/Core/Basic.lean}, and
\leanresult{IsRetrievable}
  {PhaseRetrieval/Retrieval/Core/Basic.lean}{26-L27}, respectively.
Throughout, Mathlib and BanLat refer to the already mentioned libraries
\gh[Mathlib]{https://github.com/leanprover-community/mathlib4} and
\gh[BanLat]{https://github.com/davidmunozlahoz/banlat}.
Since these projects change from time to time, let us mention that all code
references in this manuscript point to the release tagged \texttt{v0.1.0}
in PhaseRetrieval, which depends on BanLat and Mathlib at their respective
tags \texttt{v4.35.0}.
For more details on how this library handles these dependencies, see the
documentation in \gh[PhaseRetrieval]{\leanrepo}.

\subsection{Who could benefit from this project?}

Ideally, this Lean 4 library should be useful across as many areas and
communities in phase retrieval as possible. Phase retrieval problems can
actually take many forms, and the approaches to studying them vary across
research communities. These seemingly different problems,
however, often admit a common abstract formulation. Thus, definitions and even
results established at
a sufficient level of generality apply to all of them simultaneously, and,
in this spirit, something that may be well known in one community can sometimes
be transferred and impact another. 

As we will discuss in more detail in our next section, this philosophy is
already reflected in the structure of the library. In particular, its central
folder, \gh[Core]{\leanrepo/tree/\leancommit/PhaseRetrieval/Retrieval/Core},
introduces phase retrieval and stable phase retrieval in a very general
framework, that later provides a common foundation for settings ranging from
vector
and Banach lattices (see \gh[VectorLattices]%
  {\leanrepo/tree/\leancommit/PhaseRetrieval/Retrieval/VectorLattices}) to phase
  retrieval associated with frames
in Hilbert spaces (see \gh[InnerProductMeasurements]%
  {\leanrepo/tree/\leancommit/PhaseRetrieval/Retrieval/%
    InnerProductMeasurements}), as well as Gabor
measurements (see \gh[STFT]%
  {\leanrepo/tree/\leancommit/PhaseRetrieval/Retrieval/%
    InnerProductMeasurements/STFT}).
    
The generality of this framework also makes the library
particularly inviting to further extensions. Natural examples range, to
mention a few cases, from classical problems such as Fourier phase retrieval
\cite{bendory2018fourier, grohs2020phaseretrievaluniquenessstability}, to
more recent developments like phase retrieval in Fock spaces
\cite{grohs2025phase,
bortolotto2026complexanalyticproofsquarerestrictedstable} or phase retrieval
for Schrödinger evolutions \cite{PineauRamosTaylor2026, JamingMayeli2026}.
In each of the settings, the abstract framework provides a starting point
for the formalization of the corresponding uniqueness and stability
results.
    
\subsection{Why contribute to this project?} Lean 4 formalizations have become
increasingly common in the last months. This project aims to help researchers in
phase retrieval
formalize their results more quickly, in a reusable way and improve the quality of their Lean code
through a shared community effort. In this spirit, a shared library of
carefully designed definitions and preliminary results, refined through
community discussion, allows researchers to focus directly on formalizing their
own contributions, which could then be incorporated into the library and reused
in subsequent work.

As recent events in Mathematics show, to formalize a mathematical statement in
Lean can have a very wide meaning, lying anywhere in the closed
interval between \emph{an LLM has just
produced an obscure proof term that compiles} and \emph{this result is now part
of Mathlib}. Lean accepts both, but our aim should be to bring this library as
close as
possible to the right endpoint of this interval: we want others to understand,
extend, and reuse this library as a foundation for further work. Contributing to
such a shared effort gives each formalization a role beyond the result it
establishes, and provides a natural incentive to care about the quality of
formal code, even if it is produced with the help of LLMs.

This project also offers an opportunity to make already existing statements as
precise, sharp and general as possible. We have already begun doing this for the
orthogonal reduction principle in \cite[Section 3.2]{FOPT}, which shows how a
uniform stability estimate of the form
\[
  \inf_{\abs{\lambda}=1} \norm{f-\lambda g}
  \leq C\,\norm{\abs{Mf}-\abs{Mg}}
\]
can be extended from a suitable class of \emph{separated pairs} to all pairs in
the space, with at most a controlled multiplicative loss in the stability
constant $C$. In particular, the relationships between stability constants
differ across $L_2(\mu)$ spaces, normed vector lattices, and quasi-normed vector
lattices, as well as between the real and complex-valued settings. Such
distinctions, which we would not usually spell out in a paper, can be made
explicit in the library and used in future work.

This principle can also be generalized from the setting of Banach lattices to
many others in the phase retrieval community. In a research paper, traditionally
one might just invoke one of these specific versions without providing a proof,
or even any detail apart from its refined statement. The library instead allows
us to give readers a direct
reference to a proof formally verified in Lean. 

More broadly, the current state
of events challenges directly the way in which we organize human knowledge, and
libraries of this kind can complement mathematical papers by organizing results
and their relationships into a shared, reusable collection of knowledge that is
guaranteed to be correct.
Finally, LLM-assisted formalization in Lean is emerging as a research
tool that, under appropriate human guidance, can reveal alternative
approaches to known mathematical results and constructions, as
discussed, for instance, in \cite{Tao2026Erdos} and
\cite[Section~3]{MunozLahoz2026}. We expect phase retrieval to benefit from this approach as well,
providing further motivation for the community to contribute to
this project and explore together the new insights it may offer.

\section{Overview of the Library}

The main part of the library is located in the folder
\gh[Retrieval]{\leanrepo/tree/\leancommit/PhaseRetrieval/Retrieval} and is
structured in two layers. The first one is
\gh[Core]{\leanrepo/tree/\leancommit/PhaseRetrieval/Retrieval/Core}, which
contains fundamental definitions for phase retrieval and results that, as we
will see, are conceived in a very general framework and consequently can be
applied in a very broad family of settings. The second layer, building on top of
that, specializes those definitions and general results to more concrete
settings,
like vector and Banach lattices and families of measurement vectors, including
frames in
Hilbert spaces.

Let us begin by briefly discussing the main implementations in
\gh[Core]{\leanrepo/tree/\leancommit/PhaseRetrieval/Retrieval/Core}. For any
measurement map $M:X\to Y$ and equivalence relation on its domain $\sim$, we
consider \emph{retrieval up to this relation}, which means that, for all inputs
$x$ and $y$,
\begin{leanequation*}{IsRetrievable}
  {PhaseRetrieval/Retrieval/Core/Basic.lean}{26-L27}
  M(x) = M(y) \quad\Longrightarrow\quad x \sim y.
\end{leanequation*}
We obtain \emph{phase retrieval} by taking $\sim$ to be \emph{phase
equivalence}, defined by
\begin{leanequation*}{PhaseEquivalent}
  {PhaseRetrieval/Retrieval/Core/Basic.lean}{55-L57}
  x \sim y \quad\Longleftrightarrow\quad
  \exists \lambda,\ \abs{\lambda}=1
  \ \text{and}\ x=\lambda y.
\end{leanequation*}
Additionally, for a real or complex quasi-seminormed space, we consider the
\emph{phase distance} between any pair of elements as
\begin{leanequation*}{phaseDistance}
  {PhaseRetrieval/Retrieval/Core/PhaseDistance.lean}{45-L48}
  d_{\mathrm{ph}}(x,y)
  = \inf_{\abs{\lambda}=1}\norm{x-\lambda y}.
\end{leanequation*}
We also introduce the classical notions of \emph{Lipschitz} or
\emph{$\gamma$-Hölder stable phase retrieval}, defined initially over the whole
domain of the measurement map $M$ as
\begin{leanequation*}{HasLipschitzSPR}
  {PhaseRetrieval/Retrieval/Core/Stability.lean}{42-L44}
  \inf_{\abs{\lambda}=1}\norm{x-\lambda y}
    \leq C\,\norm{M(x)-M(y)} 
\end{leanequation*}
and
\begin{leanequation*}{HasHolderSPR}
{PhaseRetrieval/Retrieval/Core/Stability.lean}{80-L82}
  \inf_{\abs{\lambda}=1}\norm{x-\lambda y}
    \leq C\,\norm{M(x)-M(y)}^{\gamma}
      (\norm{x}+\norm{y})^{1-\gamma}.
\end{leanequation*}

Further \gh[Core]{\leanrepo/tree/\leancommit/PhaseRetrieval/Retrieval/Core}
results are stated for an arbitrary measurement map under a small number of
hypotheses on it, such as invariance under global phases: $M(\omega x)=M(x)$
whenever $\abs{\omega}=1$. To apply these general results in a particular phase
retrieval setting, one only
needs to verify these required hypotheses for its measurement map $M$ once.
After that is available, the corresponding results from
\gh[Core]{\leanrepo/tree/\leancommit/PhaseRetrieval/Retrieval/Core} then apply
directly as simple specializations. This way a wide portion of the results in the
concrete settings can all be built from the same foundational definitions and
results.

For instance, each setting introduces its own definition of
doing phase
retrieval, with naming and terminology adapted to the conventions of each
community, while still building on the general
retrievability definition in
\gh[Core]{\leanrepo/tree/\leancommit/PhaseRetrieval/Retrieval/Core}.
The following distinction within the library can already illustrate this
flexibility:
\begin{itemize}
  \item for a family of vectors $\Psi = \{\psi_i\}_{i \in I}$ in a Hilbert
space $H$, phase retrieval is usually formulated as a property of the system
$\Psi$: every
signal $f \in H$ must be uniquely determined, up to a global phase, by the
measurements $\abs{\langle f, \psi_i\rangle}$. One therefore specifies
the measurement family, while the ambient Hilbert space is understood
from context and recovery is always required throughout that space, as
implemented in
\leanresult{InnerProductMeasurements.DoesPR}
  {PhaseRetrieval/Retrieval/InnerProductMeasurements/Basic.lean}{30-L31}.
  \item in Banach lattices, the recovery is always understood to be that of $f$
  from the canonical absolute value or
modulus $\abs{f}$, so the measurement map is always implicit.
Instead, one needs to specify the subset $s$ on which recovery is required,
as reflected in \leanresult{VectorLattices.Real.DoesPR}
  {PhaseRetrieval/Retrieval/VectorLattices/Real/Basic.lean}{28-L29}.
\end{itemize}

The library also provides custom notation to keep formal
statements close to familiar mathematical practice. Examples include
$\mathcal{V}$ for the short-time Fourier transform (STFT) and $\mathcal{B}$
for the Bargmann transform. Most notably,
\leanfile[PhaseDistance.lean]
  {PhaseRetrieval/Retrieval/Core/PhaseDistance.lean}
introduces notation that expresses the phase distance as an infimum over
scalars of modulus one, using minimum notation when the infimum is known
to be attained. We believe this is useful because it allows users 
to read and write statements, such as the general Lipschitz stability inequality 
formalized in \leanresult{HasLipschitzSPR}{PhaseRetrieval/Retrieval/Core/Stability.lean}{42-L44}, in a form closer to 
conventional mathematical notation, while Lean translates it into the underlying formal 
expressions before checking proofs.

We now list the files that the library currently has, and briefly describe their
contents. 

\subsection{Main contents of the Library} We begin with the
general framework for phase retrieval and stability, followed by results for
inner product measurements and Banach lattices. 

\leanfolder{Core}
  {PhaseRetrieval/Retrieval/Core}

\begin{itemize}
  \item \leanfile[/Basic.lean]%
    {PhaseRetrieval/Retrieval/Core/Basic.lean}%
    \textcolor{githubrefcolor}{:}
    defines phase retrieval abstractly: equal measurements with some measurement
    map $M$ determine vectors up to multiplication with a scalar of norm one.
    Also shows that phase retrieval transfers along injective linear maps.
  \item \leanfile[/PhaseDistance.lean]%
    {PhaseRetrieval/Retrieval/Core/PhaseDistance.lean}%
    \textcolor{githubrefcolor}{:} defines the usual phase distance between two
    vectors in a real or complex quasi-seminormed space and establishes its
    basic properties. It also introduces notation to improve readability and to
    distinguish between an infimum and a minimum.
  \item \leanfile[/Stability.lean]%
    {PhaseRetrieval/Retrieval/Core/Stability.lean}%
    \textcolor{githubrefcolor}{:} defines Lipschitz- and Hölder-stable phase
    retrieval for general measurement maps on subsets of real or complex
    quasi-seminormed spaces. It shows that Lipschitz stability implies Hölder
    stability and establishes conditions under which stability extends to
    closures and transfers along linear maps.
  \item \leanfile[/OrthogonalReduction.lean]%
    {PhaseRetrieval/Retrieval/Core/OrthogonalReduction.lean}%
    \textcolor{githubrefcolor}{:} proves, for measurement maps that are
    invariant under global phases and satisfy the mixing inequality, that
    Lipschitz-stable phase retrieval on a subspace only needs to be checked on
    separated pairs: on orthogonal pairs in inner product spaces, and on
    almost-orthogonal pairs in normed and quasi-normed spaces.
  \item \leanfile[/HolderImpliesLipschitz.lean]%
    {PhaseRetrieval/Retrieval/Core/HolderImpliesLipschitz.lean}%
    \textcolor{githubrefcolor}{:} under the latter hypotheses on the measurement
    map, it shows that Hölder-stable phase retrieval implies Lipschitz-stable
    phase retrieval on a subspace in inner product, normed and quasi-normed
    spaces, with specific constant relations depending on the context.
\end{itemize}

\leanfolder{InnerProductMeasurements}
  {PhaseRetrieval/Retrieval/InnerProductMeasurements}
  contains definitions and results about (stable) phase retrieval, with the
  measurement map being magnitudes of inner products with a family of vectors.
  This includes the definition of phase retrieval with frames.

\begin{itemize}
  \item \leanfile[/Basic.lean]%
    {PhaseRetrieval/Retrieval/InnerProductMeasurements/Basic.lean}%
    \textcolor{githubrefcolor}{:}
    defines families of vectors in an inner product space doing phase retrieval.
  \item \leanfile[/ComplexTwoDim.lean]%
    {PhaseRetrieval/Retrieval/InnerProductMeasurements/ComplexTwoDim.lean}%
    \textcolor{githubrefcolor}{:}
    shows under what conditions a family of vectors does phase retrieval in
    $\mathbb{C}^2$.
  \item \leanfile[/FullSpark.lean]%
    {PhaseRetrieval/Retrieval/InnerProductMeasurements/FullSpark.lean}%
    \textcolor{githubrefcolor}{:}
    shows that a full-spark family that contains at least $2d-1$ vectors in a
    space with dimension $d$ does phase retrieval over the real scalar field.
  \item \leanfile[/MagnitudeAnalysis.lean]%
    {PhaseRetrieval/Retrieval/InnerProductMeasurements/MagnitudeAnalysis.lean}%
    \textcolor{githubrefcolor}{:}
    defines the magnitude analysis operator $\mathcal{A}$ in $\ell^2$. It proves
    some basic properties: $\mathcal{A}$ preserves norms for Parseval frames,
    $\mathcal{A}$ is absolutely homogeneous and it is $\sqrt{B}$-Lipschitz under
    an upper frame bound $B$.
  \item \leanfile[/VectorLattice.lean]%
    {PhaseRetrieval/Retrieval/InnerProductMeasurements/VectorLattice.lean}%
    \textcolor{githubrefcolor}{:}
    bridges statements between the VectorLattices setting and the
    InnerProductMeasurements setting. It connects the two definitions of doing
    phase retrieval by showing that if the analysis operator $\mathcal{T}$ is
    injective, the family of vectors does phase retrieval exactly when the
    range of $\mathcal{T}$ does phase retrieval in the vector lattice $\ell^2$.
    Also Lipschitz/Hölder stable phase retrieval transfers both ways, with
    constants rescaled by $\sqrt{A}$ and $\sqrt{B}$ from the frame bounds.
    Additionally, the non-disjointness arguments in vector lattices transfer to
    doing phase retrieval with families of vectors.
\end{itemize}

\leansubfolder{ComplementProperty}
  {PhaseRetrieval/Retrieval/InnerProductMeasurements/ComplementProperty}

\begin{itemize}[leftmargin=3em]
  \item \leanfile[/Basic.lean]%
    {PhaseRetrieval/Retrieval/InnerProductMeasurements/ComplementProperty/%
      Basic.lean}%
    \textcolor{githubrefcolor}{:}
    defines the complement property and shows that a full-spark family with
    $2d-1$ vectors, where $d$ is the dimension, has the complement property.
    Furthermore, a family that does phase retrieval has the complement property.
  \item \leanfile[/Real.lean]%
    {PhaseRetrieval/Retrieval/InnerProductMeasurements/ComplementProperty/%
      Real.lean}%
    \textcolor{githubrefcolor}{:}
    shows that over the real scalar field a family does phase retrieval exactly
    when it has the complement property.
\end{itemize}

\leansubfolder{STFT}
  {PhaseRetrieval/Retrieval/InnerProductMeasurements/STFT}

\begin{itemize}[leftmargin=3em]
  \item \leanfile[/Basic.lean]%
    {PhaseRetrieval/Retrieval/InnerProductMeasurements/STFT/Basic.lean}%
    \textcolor{githubrefcolor}{:}
    defines a Gabor system, a multi-window Gabor system and shows that they do
    phase retrieval if and only if equal spectrograms determine the signal up to
    global phase. It is also shown that phase-equivalent signals have the same
    spectrogram.
  \item \leanfile[/LatticeNonuniqueness.lean]%
    {PhaseRetrieval/Retrieval/InnerProductMeasurements/STFT/%
      LatticeNonuniqueness.lean}%
    \textcolor{githubrefcolor}{:}
    shows that spectrogram samples on a shifted lattice never determine
    square-integrable signals up to global phase, whatever the window. The
    counterexample is from \cite{grohs2022foundational}.
\end{itemize}

\leansubfolder{Stability}
  {PhaseRetrieval/Retrieval/InnerProductMeasurements/Stability}

\begin{itemize}[leftmargin=3em]
  \item \leanfile[/Basic.lean]%
    {PhaseRetrieval/Retrieval/InnerProductMeasurements/Stability/Basic.lean}%
    \textcolor{githubrefcolor}{:}
    defines Lipschitz and Hölder stable phase retrieval for families and
    introduces the $\sigma$--strong complement property. It also shows that
    stable phase retrieval implies phase retrieval and Lipschitz stable phase
    retrieval implies Hölder stable phase retrieval. Additionally, it is shown
    that stable phase retrieval gives a lower frame bound.
  \item \leanfile[/HolderImpliesLipschitz.lean]%
    {PhaseRetrieval/Retrieval/InnerProductMeasurements/Stability/%
      HolderImpliesLipschitz.lean}%
    \textcolor{githubrefcolor}{:}
    shows that for real or complex inner product spaces Hölder stable phase
    retrieval implies Lipschitz stable phase retrieval.
  \item \leanfile[/InfiniteDimensional.lean]%
    {PhaseRetrieval/Retrieval/InnerProductMeasurements/Stability/%
      InfiniteDimensional.lean}%
    \textcolor{githubrefcolor}{:}
    shows that in an infinite-dimensional Hilbert space, no family of vectors
    does Lipschitz-stable or Hölder-stable phase retrieval. It mainly follows
    the ideas in \cite{cahill2016phase}.
  \item \leanfile[/OrthogonalReduction.lean]%
    {PhaseRetrieval/Retrieval/InnerProductMeasurements/Stability/%
      OrthogonalReduction.lean}%
    \textcolor{githubrefcolor}{:}
    shows that in real or complex inner product spaces Lipschitz-stable phase
    retrieval can be tested on orthogonal pairs.
  \item \leanfile[/Real.lean]%
    {PhaseRetrieval/Retrieval/InnerProductMeasurements/Stability/Real.lean}%
    \textcolor{githubrefcolor}{:}
    shows that in a real inner product space a family with the $\sigma$-strong
    complement property does Lipschitz-stable phase retrieval.
\end{itemize}

\leanfolder{VectorLattices}
  {PhaseRetrieval/Retrieval/VectorLattices} contains the theory
of phase retrieval and stable phase retrieval in vector lattices, where we aim
to recover an element $f$ from its absolute value/modulus $\abs{f}$. We treat
separately the formulations in real and complex vector lattices:

% Indent the subfolders without adding folder bullets.
\leansubfolder{Real}
  {PhaseRetrieval/Retrieval/VectorLattices/Real}

\begin{itemize}[leftmargin=3em]
  \item \leanfile[/Basic.lean]%
    {PhaseRetrieval/Retrieval/VectorLattices/Real/Basic.lean}%
    \textcolor{githubrefcolor}{:}
    defines subsets of real vector lattices that do phase retrieval.
  \item \leanfile[/DisjointVectors.lean]%
    {PhaseRetrieval/Retrieval/VectorLattices/Real/DisjointVectors.lean}%
    \textcolor{githubrefcolor}{:}
    proves that a subspace of a real vector lattice does PR if and only if it
    contains no pair of nonzero disjoint vectors. It also characterizes
    quantitatively Lipschitz-SPR by a uniform positive lower bound on $\lVert
    |u|\wedge|v|\rVert$ over all pairs of unit vectors in the subspace.
  \item \leanfile[/Stability.lean]%
    {PhaseRetrieval/Retrieval/VectorLattices/Real/Stability.lean}%
    \textcolor{githubrefcolor}{:}
    defines the Lipschitz- and Hölder-SPR conditions for subsets of real
    vector lattices equipped with a quasi-seminorm, and shows that the Lipschitz
    condition implies the Hölder one with the same stability constant.
  \item \leanfile[/OrthogonalReduction.lean]%
    {PhaseRetrieval/Retrieval/VectorLattices/Real/OrthogonalReduction.lean}%
    \textcolor{githubrefcolor}{:}
    reduces the verification of Lipschitz-SPR on subspaces of real $L_2(\mu)$ to
    orthogonal pairs, and to pairs with sufficiently large phase distance in
    real normed and quasi-normed vector lattices, showing that the stability
    constant is preserved in each case.
  \item \leanfile[/HolderImpliesLipschitz.lean]%
    {PhaseRetrieval/Retrieval/VectorLattices/Real/HolderImpliesLipschitz.lean}%
    \textcolor{githubrefcolor}{:}
    shows that, with an appropriate modification in the stability constant,
    Hölder-SPR implies Lipschitz-SPR on subspaces of real $L_2(\mu)$, normed and
    quasi-normed real vector lattices, with different constant relations
    depending on the scenario.
\end{itemize}

\leansubfolder{Complex}
  {PhaseRetrieval/Retrieval/VectorLattices/Complex}

\begin{itemize}[leftmargin=3em]
  \item \leanfile[/Basic.lean]%
    {PhaseRetrieval/Retrieval/VectorLattices/Complex/Basic.lean}%
    \textcolor{githubrefcolor}{:}
    defines subsets of complex vector lattices that do phase retrieval.
  \item \leanfile[/DisjointVectors.lean]%
    {PhaseRetrieval/Retrieval/VectorLattices/Complex/DisjointVectors.lean}%
    \textcolor{githubrefcolor}{:}
    shows that a subspace of a complex vector lattice that does phase retrieval
    contains no pair of nonzero disjoint vectors.
  \item \leanfile[/Conjugation.lean]%
    {PhaseRetrieval/Retrieval/VectorLattices/Complex/Conjugation.lean}%
    \textcolor{githubrefcolor}{:}
    shows that a subspace closed under conjugation does phase retrieval if and
    only if its dimension is at most one.
  \item \leanfile[/Stability.lean]%
    {PhaseRetrieval/Retrieval/VectorLattices/Complex/Stability.lean}%
    \textcolor{githubrefcolor}{:}
    defines the Lipschitz and Hölder SPR conditions for subsets of complex
    vector lattices equipped with a quasi-seminorm, and shows that the Lipschitz
    condition implies the Hölder one with the same stability constant.
  \item \leanfile[/OrthogonalReduction.lean]%
    {PhaseRetrieval/Retrieval/VectorLattices/Complex/OrthogonalReduction.lean}%
    \textcolor{githubrefcolor}{:}
    reduces the verification of Lipschitz-SPR over some subspace to pairs within
    it with sufficiently large phase distance, with explicit control of the
    stability constant in both normed and quasi-normed settings.
  \item \leanfile[/HolderImpliesLipschitz.lean]%
    {PhaseRetrieval/Retrieval/VectorLattices/Complex/%
      HolderImpliesLipschitz.lean}%
    \textcolor{githubrefcolor}{:}
    shows that, with an appropriate modification of the stability constant,
    Hölder-SPR implies Lipschitz-SPR on subspaces of normed and quasi-normed
    complex vector lattices, with different constant relations depending on the
    setting. The quasi-normed case assumes a uniform Euclidean comparison on
    two-dimensional subspaces.
\end{itemize}

\subsection{Supporting material of the Library} Other parts of the library develop 
the necessary background in frame theory, time-frequency or complex analysis that 
is needed to support further results. Also, some worked examples aim to show the 
concept of using this library to formalize research-level phase retrieval results
and transfer results from one setting to another. In the long term, we think that 
some of this supporting material could find a more natural home in other libraries, 
such as BanLat or even Mathlib, depending on the mathematical content 
of the individual results.

\leanfolder{FrameTheory}
  {PhaseRetrieval/FrameTheory}
  contains the definition of lower and upper frame bounds, frames, tight frames
  and Parseval frames. It also defines the analysis operator into $\ell^2$. For
  finite-dimensional spaces full-spark families are introduced and it is shown
  that a finite family is a frame exactly when it spans the space.

  \leanfolder{TimeFrequency}
  {PhaseRetrieval/TimeFrequency}
  defines time and frequency shifts and the short-time Fourier transform (STFT)
  and STFT identities for general functions and for $L^2$. Also the
  orthogonality relations for the STFT are stated. Furthermore, the Bargmann
  transform is introduced with its relations to the STFT. Lastly, the ambiguity
  function is introduced and its relations are proved.

\leanfolder{Analysis}
  {PhaseRetrieval/Analysis}

\leansubfolder{Complex}
  {PhaseRetrieval/Analysis/Complex}
  defines Fock spaces, polyanalytic Fock spaces and the translation invariant
  derivative. Introduces uniqueness sets and shows that a set of lower density
  greater than $\alpha/\pi$ is a uniqueness set for entire functions of Gaussian
  growth $\alpha$. Finally it shows that two entire functions with vanishing
  Wronskian are proportional.

\leansubfolder{NormedSpace}
  {PhaseRetrieval/Analysis/NormedSpace}
  shows that every two-dimensional real or complex normed space admits an
  equivalent Hilbert norm with distortion at most $\sqrt{2}$.

\leansubfolder{QuasiNormed}
  {PhaseRetrieval/Analysis/QuasiNormed}
  equips the self-adjoint part of a space with the restriction of its ambient
  quasi-seminorm.

\leanfolder{Geometry}
  {PhaseRetrieval/Geometry}
  proves that in a two-dimensional real inner product space, the distances from
  a point to three reference points determine the point exactly when the three
  points are not collinear.

\leanfolder{LinearAlgebra}
  {PhaseRetrieval/LinearAlgebra}
  shows that in a finite-dimensional inner product space, linearly independent
  families with at most as many vectors as the dimension of the space are dense,
  and open on finite sets of indices. Furthermore, it is shown that a lattice
  has lower density $1/ \text{covolume}$.

\leanfolder{MeasureTheory}
  {PhaseRetrieval/MeasureTheory}
  defines the lower density of a set and states its invariance under
  translations.

\leanfolder{Examples}
  {PhaseRetrieval/Examples}

\begin{itemize}
  \item \leanfile[/FourWindowSTFT.lean]%
    {PhaseRetrieval/Examples/FourWindowSTFT.lean}%
    \textcolor{githubrefcolor}{:}
    states the main results by \cite{Grohs_2025}. It shows uniqueness for four
    window STFT when sampling on fine-enough lattices.
\end{itemize}

\leansubfolder{VectorLattices}
  {PhaseRetrieval/Examples/VectorLattices}

\begin{itemize}[leftmargin=3em]
  \item \leanfile[/Ellp.lean]%
    {PhaseRetrieval/Examples/VectorLattices/Ellp.lean}%
    \textcolor{githubrefcolor}{:} shows that no infinite-dimensional subspace of
    real or complex $\ell_p$ does Lipschitz-SPR. This is used to provide an
    alternative proof for the fact that countable real frames in
    infinite-dimensional inner product spaces cannot do Lipschitz-SPR.
\end{itemize}

\subsubsection*{%
  \texorpdfstring{%
    \upshape\color{githubrefcolor}%
    \leanfile[PhaseRetrieval.lean]{PhaseRetrieval.lean}\nopunct%
  }{PhaseRetrieval.lean}%
} is the general import file for the whole library.

\section{Expanding and contributing to the library}

Following the philosophy of BanLat \cite[pp.~2--3]{MunozLahoz2026},
we conceive \gh[PhaseRetrieval]{\leanrepo} as a library whose development should
be guided primarily
by research interests and, just as importantly, should fit naturally into
researchers' day-to-day work and routine: although a systematic formalization of
the entire phase
retrieval literature would be an interesting project, it would require a
substantial collective effort. Instead, we encourage researchers formalizing
their papers to try to build on
this library and, in doing so, to consider enriching it with
definitions and central results from their area that could support and
simplify future and even already existing formalizations.

Below we briefly describe some directions in phase retrieval for which we
believe
the library already provides a promising foundation. We hope,
however, that this list is far from exhaustive.

\begin{description}[itemsep=0.4\baselineskip]
    \item[Further examples and formalized papers]
    Adding more worked examples could illustrate how to use the library to
    formalize research results, combine its existing tools, and transfer
    results between different settings. It could also improve
    the general quality of the foundations of the library. References to papers
    formalized
    using PhaseRetrieval, including those developed in separate projects,
    could also help readers find relevant examples and build on existing
    work. 

  \item[Fourier phase retrieval]
    The general definition of retrievability up to some equivalence relation in
    \gh[Core]{\leanrepo/tree/\leancommit/PhaseRetrieval/Retrieval/Core} already
    gives us the possibility of natively incorporating the \emph{trivial
    ambiguities} of the Fourier phase retrieval problem next to global phase \cite{grohs2020phaseretrievaluniquenessstability}. 

  \item[Phase retrieval in concrete function spaces]
  Phase retrieval has been studied in concrete Banach lattices, such as
  $L_p(\mu)$-spaces \cite{FOPT,ChristPineauTaylor2024,AbdallaEtAl2026} and
  $C(K)$-spaces \cite{GarciaSanchezDeHevia2025,GarciaSanchezDeHeviaTaylor2025},
  to mention only a few examples. Formalizing results in these concrete settings
  would provide further
  applications of the library's general theory.
  Moreover, developing the necessary background 
  could also lead to contributions of fundamental results about 
  these spaces to 
  BanLat, or even Mathlib.

  \item[Continuous frames and Banach spaces]
    Some results about the complement property and instability of phase
    retrieval
    from frame measurements, as proven in \cite{cahill2016phase}, can be
    extended in a natural
    way to continuous frames in Banach spaces, as considered in
    \cite{alaifari2016phaseretrievalgeneralsetting}.

  \item[Alternative metrics for phase retrieval] The usual phase distance 
  sometimes has other natural replacements, as is considered in
  \cite{BalanZou2016} and, more recently,
  in \cite{NeedellEtAl2026}, where suitable operator measurements allow
    stable recovery in infinite-dimensional Hilbert spaces, beyond the
    frame setting considered in \cite{cahill2016phase}. Developing these
    metrics and their relationships with the usual phase distance would
    extend the library's stability framework.
  \item[Recovery from wavelet measurements]
    As another type of measurement, wavelets could be introduced \cite{Alaifari_2023, alaifari2024uniquewaveletsignretrieval}, for example
    the Cauchy wavelet used in \cite{mallat2015phase}.
    This would also allow us to formalize stability results for wavelet phase retrieval \cite{chen2026stable, alaifari2019stable}.

  \item[Local stability estimates]
    Some works establish stable phase retrieval estimates with constants
    depending on a fixed reference signal, as in the study of STFT phase
    retrieval in \cite{BertoliniEtAl2026}. Formalizing such estimates would
    extend the library's stability theory to signal-dependent bounds and
    connect it with further developments in time-frequency analysis.

    \item[Stability on nonlinear signal classes]
    Suitable nonlinear subsets of infinite-dimensional spaces can do
    stable phase retrieval even when stability fails on linear classes
    containing them.
    The library already considers general inequalities defined over subsets, but
    further developments could include concrete signal classes and
    examples distinguishing Hölder from Lipschitz stability, as studied in
    \cite{FreemanTaylor2025}.

  \item[Phase retrieval for Schrödinger evolutions]
    The general measurement framework provides a natural setting for
    formulating recovery of initial data from the modulus of its
    Schrödinger evolution, as considered recently, for instance, in
    \cite{Jaming2025Schrodinger, JamingMayeli2026, PineauRamosTaylor2026,
    FangHou2026}. Together with the
    available Fourier analysis infrastructure, the library offers a starting
    point for
    developing this theory.

  \item[Sampling and phase retrieval] 
    Another natural addition to the library would be the formalization of 
    sampling results in phase retrieval. The classical Nyquist-Shannon sampling 
    theorem establishes that a bandlimited signal can be reconstructed from 
    samples taken at the Nyquist rate \cite{shannon-nyquist}. In the phaseless setting, we generally require additional measurements. For instance, real-valued bandlimited functions can be recovered up to global sign from unsigned samples taken at more than twice the Nyquist rate \cite{Thakur_2010}. Related sampling results can be obtained for Gabor and wavelet phase retrieval \cite{Wellershoff_2022, Alaifari_2023}.

  \item[Phase retrieval, complex analysis and uniqueness sets] 
    A further direction is to develop the analytic background needed for
    phase retrieval in spaces of entire functions. Examples include
    uniqueness and stability results in Fock spaces, whose definitions are
    already present in the library, as in
    \cite{grohs2025phase}, \cite{BertoliniEtAl2026} or
    \cite{bortolotto2026complexanalyticproofsquarerestrictedstable}.
    One could also consider Paley-Wiener theory and the classical description
    of ambiguities through zero-flipping, including its stability properties
    \cite{JamingKellayPerez2022}, or
    Fourier uniqueness pairs and their connections with Pauli pairs, see
    \cite{RamosSousa2022},
    \cite{KulikovNazarovSodin2025} or \cite{RamosSousa2024}.
\end{description}

We welcome everyone interested in these or any other topic in phase retrieval to contribute 
to this project and take part in this formalization effort. Inspired by
\gh[Mathlib's contribution model]%
{https://mathlib.org/contribute/how-to-contribute.html},
proposed changes should be submitted through GitHub pull requests,
where they can be reviewed and refined by the community before being
incorporated into the library, just as a usual paper would be. Since the
contribution process
may evolve over time, we refer the interested reader of this (rather
static) document to \gh[PhaseRetrieval]{\leanrepo} for current instructions on how
to contribute. \\[1pt]

% Leave mathematical insights out for now; revisit if suitable examples emerge.

\begin{acknowledgments} 
We would like to thank Rima Alaifari, Teresa Luque, David Muñoz-Lahoz and Pedro Tradacete for many valuable
discussions about this
project and the emerging new role of Lean
formalization in mathematics, as well
as for their comments and suggestions that helped improve earlier versions
of this manuscript.
\end{acknowledgments}

\begin{AIDisclosure}
For this manuscript,  we have limited our use of LLMs, particularly Claude Opus 5.5 and GPT 6.1 Sol,
to helping polish the wording and checking that all
links to the Lean code in the library work as expected. Apart from that, we have tried 
to maximize the use of our own voice to share our conception of the library and our view 
of how this Lean formalization effort can bring people working on these problems closer together.  

In turn, the code presented in this library was developed
with the assistance of Claude Opus 5.5, Fable 5.2 and GPT models ranging
from the 5.6 to the more recent 6.2 series.
\end{AIDisclosure}
  
\bibliographystyle{amsalpha}
\bibliography{refs}

@article{FOPT,
  title = {Stable phase retrieval in function spaces},
  author = {Freeman, D. and Oikhberg, T. and Pineau, B. and Taylor, M. A.},
  journal = {Math. Ann.},
  volume = {390},
  number = {1},
  pages = {1--43},
  year = {2024},
}

@inproceedings{Jaming2025Schrodinger,
  author = {Jaming, P.},
  title = {Phase retrieval for solutions of the {Schr{\"o}dinger} equations},
  booktitle = {2025 International Conference on Sampling Theory and Applications ({SampTA})},
  pages = {1--5},
  year = {2025},
}

@misc{JamingMayeli2026,
  author = {Jaming, P. and Mayeli, A.},
  title = {Dynamical phase retrieval for {Schr{\"o}dinger} evolution on finite graphs},
  year = {2026},
  eprint = {2607.26705},
  archivePrefix = {arXiv},
  primaryClass = {math.CA},
  url = {https://arxiv.org/abs/2607.26705},
  note = {\href{https://arxiv.org/abs/2607.26705}{arXiv:2607.26705}},
}

@misc{PineauRamosTaylor2026,
  author = {Pineau, B. and Ramos, J. P. G. and Taylor, M. A.},
  title = {Phase retrieval for {Schr{\"o}dinger} evolutions},
  year = {2026},
  eprint = {2609.30511},
  archivePrefix = {arXiv},
  primaryClass = {math.AP},
  url = {https://arxiv.org/abs/2609.30511},
  note = {\href{https://arxiv.org/abs/2609.30511}{arXiv:2609.30511}},
}

@misc{BertoliniEtAl2026,
  author = {Bertolini, S. and de Dios Pont, J. and Pineau, B. and Taylor, M. A. and Ramos, J. P. G.},
  title = {{$L^2$}-stability for {STFT} phase retrieval},
  year = {2026},
  eprint = {2605.20527},
  archivePrefix = {arXiv},
  primaryClass = {math.FA},
  url = {https://arxiv.org/abs/2605.20527},
  note = {\href{https://arxiv.org/abs/2605.20527}{arXiv:2605.20527}},
}

@article{ChristPineauTaylor2024,
  author = {Christ, M. and Pineau, B. and Taylor, M. A.},
  title = {Examples of {H{\"o}lder}-stable phase retrieval},
  journal = {Math. Res. Lett.},
  volume = {31},
  number = {5},
  pages = {1339--1352},
  year = {2024},
}

@misc{AbdallaEtAl2026,
  author = {Abdalla, P. and de Dios Pont, J. and Ramos, J. P. G. and Taylor, M. A.},
  title = {Stable phase retrieval for spans of independent random variables},
  year = {2026},
  eprint = {2607.06693},
  archivePrefix = {arXiv},
  url = {https://arxiv.org/abs/2607.06693},
  note = {\href{https://arxiv.org/abs/2607.06693}{arXiv:2607.06693}},
}

@misc{GarciaSanchezDeHevia2025,
  author = {Garc{\'\i}a-S{\'a}nchez, E. and de Hevia, D.},
  title = {Isometric embeddings into {$C(K)$}-spaces doing
           stable phase retrieval},
  year = {2025},
  eprint = {2512.08110},
  archivePrefix = {arXiv},
  url = {https://arxiv.org/abs/2512.08110},
  note = {\href{https://arxiv.org/abs/2512.08110}{arXiv:2512.08110}},
}

@article{GarciaSanchezDeHeviaTaylor2025,
  author = {Garc{\'\i}a-S{\'a}nchez, E. and de Hevia, D. and Taylor, M. A.},
  title = {On the existence of large subspaces of {$C(K)$}
           that perform stable phase retrieval},
  journal = {Adv. Math.},
  volume = {508},
  year = {2027},
  pages = {Article~111408},
}

@misc{FangHou2026,
  author = {Fang, X. and Hou, S.},
  title = {The {Pauli} problem for finitely many quadratures},
  year = {2026},
  eprint = {2612.01046},
  archivePrefix = {arXiv},
  primaryClass = {math.FA},
  url = {https://arxiv.org/abs/2612.01046},
  note = {\href{https://arxiv.org/abs/2612.01046}{arXiv:2612.01046}},
}

@misc{FreemanTaylor2025,
  author = {Freeman, D. and Taylor, M. A.},
  title = {The {Cahill--Casazza--Daubechies} problem on
           {H{\"o}lder} stable phase retrieval},
  year = {2025},
  eprint = {2512.08806},
  archivePrefix = {arXiv},
  primaryClass = {math.FA},
  url = {https://arxiv.org/abs/2512.08806},
  note = {\href{https://arxiv.org/abs/2512.08806}{arXiv:2512.08806}},
}

@misc{MunozLahoz2026,
  author = {Mu{\~n}oz-Lahoz, D.},
  title = {The {Banach} lattice {Lean} library},
  year = {2026},
  eprint = {2608.07388},
  archivePrefix = {arXiv},
  primaryClass = {math.FA},
  url = {https://arxiv.org/abs/2608.07388},
  note = {\href{https://arxiv.org/abs/2608.07388}{arXiv:2608.07388}},
}

@article{grohs2022foundational,
  title = {On foundational discretization barriers in {STFT} phase retrieval},
  author = {Grohs, P. and Liehr, L.},
  journal = {J. Fourier Anal. Appl.},
  volume = {28},
  number = {2},
  year = {2022},
  publisher = {Springer},
  pages = {Article~39},
}

@article{cahill2016phase,
  title = {Phase retrieval in infinite-dimensional {Hilbert} spaces},
  author = {Cahill, J. and Casazza, P. G. and Daubechies, I.},
  journal = {Trans. Amer. Math. Soc. Ser. B},
  volume = {3},
  number = {3},
  pages = {63--76},
  year = {2016},
}

@article{Grohs_2025,
  title = {Multi-window {STFT} phase retrieval: lattice uniqueness},
  volume = {288},
  issn = {0022-1236},
  number = {3},
  journal = {J. Funct. Anal.},
  publisher = {Elsevier BV},
  author = {Grohs, P. and Liehr, L. and Rathmair, M.},
  year = {2025},
  month = Feb,
  pages = {Article~110733},
}

@article{alaifari2016phaseretrievalgeneralsetting,
  title = {Phase retrieval in the general setting of continuous frames for {Banach} spaces},
  author = {Alaifari, R. and Grohs, P.},
  journal = {SIAM J. Math. Anal.},
  volume = {49},
  number = {3},
  pages = {1895--1911},
  year = {2017},
}

@article{BalanZou2016,
  author = {Balan, R. and Zou, D.},
  title = {On {Lipschitz} analysis and {Lipschitz} synthesis for the phase retrieval problem},
  journal = {Linear Algebra Appl.},
  volume = {496},
  pages = {152--181},
  year = {2016},
}

@misc{NeedellEtAl2026,
  author = {Needell, D. and Plan, Y. and Szczepanski, T. and Y{\i}lmaz, {\"O}.},
  title = {Stable phase retrieval from operator measurements},
  year = {2026},
  eprint = {2611.27085},
  archivePrefix = {arXiv},
  primaryClass = {math.FA},
  url = {https://arxiv.org/abs/2611.27085},
  note = {\href{https://arxiv.org/abs/2611.27085}{arXiv:2611.27085}},
}

@article{mallat2015phase,
  title = {Phase retrieval for the {Cauchy} wavelet transform},
  author = {Mallat, S. and Waldspurger, I.},
  journal = {J. Fourier Anal. Appl.},
  volume = {21},
  number = {6},
  pages = {1251--1309},
  year = {2015},
  publisher = {Springer},
}

@article{grohs2025phase,
  title={Phase retrieval in {Fock} space and perturbation of {Liouville} sets},
  author={Grohs, P. and Liehr, L. and Rathmair, M.},
  journal={Rev. Mat. Iberoam.},
  volume={41},
  number={3},
  pages={969--1008},
  year={2025},
}

@misc{bortolotto2026complexanalyticproofsquarerestrictedstable,
      title={A complex-analytic proof of square-restricted stable phase retrieval in {Fock} space}, 
      author={Bortolotto, C. and Ramos, J. P. G.},
      year={2026},
      eprint={2608.26365},
      archivePrefix={arXiv},
      primaryClass={math.CV},
      url={https://arxiv.org/abs/2608.26365},
  note = {Accepted for publication in \emph{Commun. Math.},
          \href{https://arxiv.org/abs/2608.26365}{arXiv:2608.26365}},
}

@incollection{bendory2018fourier,
  title={Fourier phase retrieval: uniqueness and algorithms},
  author={Bendory, T. and Beinert, R. and Eldar, Y. C.},
  booktitle={Compressed Sensing and its Applications: Second International MATHEON Conference 2015},
  pages={55--91},
  year = {2017},
  publisher = {Birkh{\"a}user},
}

@article{grohs2020phaseretrievaluniquenessstability,
      title={Phase retrieval: uniqueness and stability}, 
      author={Grohs, P. and Koppensteiner, S. and Rathmair, M.},
      year={2020},
  journal = {SIAM Rev.},
  volume = {62},
  number = {2},
  pages = {301--350},
}

@article{JamingKellayPerez2022,
  author = {Jaming, P. and Kellay, K. and Perez, III, R.},
  title = {On the effect of zero-flipping on the stability of the phase
           retrieval problem in the {Paley--Wiener} class},
  journal = {Monatsh. Math.},
  volume = {198},
  number = {4},
  pages = {757--776},
  year = {2022},
}

@article{RamosSousa2022,
  author = {Ramos, J. P. G. and Sousa, M.},
  title = {Fourier uniqueness pairs of powers of integers},
  journal = {J. Eur. Math. Soc.},
  volume = {24},
  number = {12},
  pages = {4327--4351},
  year = {2022},
}

@article{KulikovNazarovSodin2025,
  author = {Kulikov, A. and Nazarov, F. and Sodin, M.},
  title = {Fourier uniqueness and non-uniqueness pairs},
  journal = {J. Math. Phys. Anal. Geom.},
  volume = {21},
  number = {1},
  pages = {84--130},
  year = {2025},
}

@misc{RamosSousa2024,
  author = {Ramos, J. P. G. and Sousa, M.},
  title = {On {Pauli} pairs and {Fourier} uniqueness problems},
  year = {2024},
  eprint = {2410.12065},
  archivePrefix = {arXiv},
  primaryClass = {math.CA},
  url = {https://arxiv.org/abs/2410.12065},
  note = {\href{https://arxiv.org/abs/2410.12065}{arXiv:2410.12065}},
}

@article{Alaifari_2023,
   title={Phase retrieval of bandlimited functions for the wavelet transform},
   volume={64},
   ISSN={1063-5203},
   journal={Appl. Comput. Harmon. Anal.},
   publisher={Elsevier BV},
   author={Alaifari, R. and Bartolucci, F. and Wellershoff, M.},
   year={2023},
   month=May,
   pages={102--117},
}

@article{alaifari2024uniquewaveletsignretrieval,
      title={Unique wavelet sign retrieval from samples without bandlimiting}, 
      author={Alaifari, R. and Bartolucci, F. and Wellershoff, M.},
      journal={Proc. Amer. Math. Soc. Ser. B},
      volume={11},
      pages={330--344},
      year={2024},
}

@article{chen2026stable,
  title={Stable multi-wavelet phase retrieval under discrete sampling},
  author={Chen, G.},
  journal={Results Appl. Math.},
  volume={30},
  pages={Article~100706},
  year={2026},
  publisher={Elsevier}
}

@article{alaifari2019stable,
  title={Stable phase retrieval in infinite dimensions},
  author={Alaifari, R. and Daubechies, I. and Grohs, P. and Yin, R.},
  journal={Found. Comput. Math.},
  volume={19},
  number={4},
  pages={869--900},
  year={2019},
  publisher={Springer}
}

@article{Thakur_2010,
   title={Reconstruction of Bandlimited Functions from Unsigned Samples},
   volume={17},
   ISSN={1531-5851},
   number={4},
   journal={J. Fourier Anal. Appl.},
   publisher={Springer Science and Business Media LLC},
   author={Thakur, G.},
   year={2011},
   month=Aug,
   pages={720--732},
}

@article{Wellershoff_2022,
   title={Sampling at twice the {Nyquist} rate in two frequency bins guarantees uniqueness in {Gabor} phase retrieval},
   volume={29},
   ISSN={1531-5851},
   number={1},
   journal={J. Fourier Anal. Appl.},
   publisher={Springer Science and Business Media LLC},
   author={Wellershoff, M.},
   year={2023},
   pages={Article~7},
}

@ARTICLE{shannon-nyquist,
  author={Shannon, C. E.},
  journal={Proc. IRE},
  title={Communication in the Presence of Noise}, 
  year={1949},
  volume={37},
  number={1},
  pages={10--21},
}

@misc{Tao2026Erdos,
  author = {Tao, T.},
  title = {{AI} contributions to {Erd{\H{o}}s} problems},
  howpublished = {Aarhus Mathematics \& AI
                  Workshop, Aarhus Institute of Advanced Studies},
  month = jan,
  year = {2026},
  url = {https://terrytao.wordpress.com/wp-content/uploads/2026/01/ai-contributions-to-erdos-problems.pdf},
  note = {          \href{https://terrytao.wordpress.com/wp-content/uploads/2026/01/ai-contributions-to-erdos-problems.pdf}{Slides}
         },
}

\end{document}